\documentclass[11pt]{article}

\usepackage[T1]{fontenc}
\usepackage[margin=1in]{geometry}
\usepackage{amsmath,amssymb,amsthm}
\usepackage{float}
\usepackage{mathtools}
\usepackage{microtype}
\usepackage{tikz}
\usetikzlibrary{arrows.meta}
\usepackage[numbers,sort&compress]{natbib}
\usepackage[hidelinks]{hyperref}

\numberwithin{equation}{section}
\newtheorem{theorem}{Theorem}[section]
\newtheorem{lemma}[theorem]{Lemma}
\newtheorem{proposition}[theorem]{Proposition}
\newtheorem{corollary}[theorem]{Corollary}
\theoremstyle{definition}
\newtheorem{definition}[theorem]{Definition}
\newtheorem{example}[theorem]{Example}
\theoremstyle{remark}

\newcommand{\Imm}{\operatorname{Imm}^{\mathrm{TL}}}
\newcommand{\TL}{\operatorname{TL}}
\newcommand{\NN}{\mathbb Z_{\ge0}}
\newcommand{\QQ}{\mathbb Q}
\newcommand{\wt}{\operatorname{wt}}
\newcommand{\Id}{\operatorname{Id}}

\title{Positive Laurent Expressions for Temperley--Lieb Immanants}
\author{Chau Nguyen} 
\date{}

\begin{document}
\maketitle

\begin{abstract}
\setlength{\leftskip}{1cm}
\setlength{\rightskip}{1cm}
\noindent Each noncrossing perfect matching defines a Temperley–Lieb immanant, a polynomial in the matrix entries. Although their expansions in matrix entries can have negative
coefficients, we show that every Temperley--Lieb immanant of a generic
$n\times n$ matrix has a Laurent expansion with nonnegative integer
coefficients in the $n^2$ initial minors. This answers Question~6.1 of
Rhoades and Skandera. We apply the Rhoades--Skandera
path formula to the Fomin--Zelevinsky planar network and express its
edge weights as Laurent monomials in the initial minors. This gives
an explicit expansion and a common monomial denominator for all
diagrams of size $n$.
\end{abstract}

\section{Introduction}

The determinant is an alternating sum in the matrix entries. Dodgson
condensation computes it recursively from smaller solid minors, which
use consecutive rows and columns. The last step
gives a Laurent expression in these minors. For more general matrix polynomials, we can
ask whether using minors as coordinates and allowing monomial
denominators can also eliminate negative coefficients.

We study Temperley--Lieb (TL) immanants in the sense of
\citet{RhoadesSkandera2005}, using the conventions of
Section~\ref{sec:definitions}. For $n\le 5$, they note that every such
immanant can be written as a subtraction-free Laurent polynomial in
matrix minors. They ask whether this holds for all $n$
\citep[Question~6.1]{RhoadesSkandera2005}.
We use the $n^2$ initial minors as a common set of coordinates for all Temperley–Lieb immanants of size $n$.

\begin{theorem}[]
\label{thm:main}
Let $X$ be a generic $n\times n$ matrix and let
$\tau\in\mathcal B_n$ be a Temperley--Lieb diagram.
Then $\Imm_\tau(X)$ is a nonzero Laurent polynomial in the
initial minors of $X$ with nonnegative integer coefficients.

Moreover, there is a nonzero Laurent polynomial
$F_\tau$ with nonnegative integer coefficients such that
\begin{equation}\label{eq:main}
\Imm_\tau(X)
=F_\tau\bigl(y_{11}(X),\ldots,y_{nn}(X)\bigr).
\end{equation}
\end{theorem}

The proof combines two results.
\citet[Theorem~5 and Lemma~6]{FominZelevinsky2000} describe a fixed
planar network whose edge weights are Laurent monomials in the initial
minors. \citet[Theorem~3.4]{RhoadesSkandera2005} give a positive path
expansion for each TL immanant of a path matrix. We give explicit formulas for the edge weights and show that the
network reconstructs a matrix from its initial minors when the matrix
entries are treated as independent variables. Substituting these
weights into the path expansion gives the desired Laurent expression.

For ordinary minors, this same substitution argument is already described
by \citet[paragraph following Conjecture~19]{FominZelevinsky2000}.
Here the TL path formula supplies the positive polynomial to which the
initial-minor substitution is applied.

A variant of Dodgson condensation gives the $\lambda$-determinant
of \citet{RobbinsRumsey1986}. Its Laurent expansion in the matrix
entries is indexed by alternating sign matrices. The related
octahedron recurrence also gives Laurent polynomials in its initial
values \citep{FominZelevinsky2002Laurent}. In this case \citet{Speyer2007}
gives a positive formula with terms indexed by perfect matchings.

In a cluster algebra, every cluster variable is a Laurent polynomial
in the variables of any fixed cluster, with coefficients in the
coefficient ring
\citep[Theorem~3.1]{FominZelevinsky2002Cluster}.
\citet[Theorem~5.1]{LamPylyavskyy2016} show that this property also
holds in Laurent phenomenon algebras, which allow more general
exchange polynomials. In our expansion, each coefficient
counts the path families that give its Laurent monomial.

We define TL immanants in Section~\ref{sec:definitions} and recall
the path formulas for minors and TL immanants in
Section~\ref{sec:networks}.
Section~\ref{sec:coordinates} derives explicit formulas for the
network weights in terms of the initial minors.
Section~\ref{sec:proof} proves Theorem~\ref{thm:main} and gives a
common monomial denominator.

\section{Minors and Temperley--Lieb immanants}
\label{sec:definitions}

Let $n\ge1$ and let $X=(x_{ij})_{1\le i,j\le n}$ be a matrix of
algebraically independent variables over $\QQ$. We work in the
polynomial ring $\QQ[x_{ij}]$ and its field of fractions $\QQ(x_{ij})$.
Write $[a,b]=\{a,a+1,\ldots,b\}$ and $[n]=[1,n]$.
We write permutations in one-line notation and compose them as
functions, so $(\sigma\tau)(i)=\sigma(\tau(i))$.

\begin{definition}[Matrix minors and initial minors]
For $I,J\subseteq[n]$ with $|I|=|J|$, set
\[
\Delta_{I,J}(X)=\det X_{I,J},
\]
where the rows and columns are listed in increasing order. The empty
minor is $1$. A nonempty minor is \emph{solid} if both index sets are
intervals. It is \emph{initial} if it is solid and its row or column
interval begins at $1$.

For $1\le i,j\le n$, define
\begin{equation}\label{eq:initial}
y_{ij}(X)=\Delta_{[i-r+1,i],[j-r+1,j]}(X),
\qquad r=\min(i,j).
\end{equation}
These are the $n^2$ nonempty initial minors.
\end{definition}

\begin{example}[]\label{ex:initial-minors}
Each $y_{ij}$ is the initial minor whose lower-right corner is
$(i,j)$. When $n=3$, the initial minors are
\[
\begin{matrix}
x_{11}&x_{12}&x_{13}\\
x_{21}&\Delta_{12,12}&\Delta_{12,23}\\
x_{31}&\Delta_{23,12}&\det X.
\end{matrix}
\]
For instance, $y_{23}=x_{12}x_{23}-x_{13}x_{22}$.
\end{example}

\begin{definition}[Positive Laurent expressions]
A \emph{positive Laurent polynomial} is a finite nonzero sum
\[
\sum_{\alpha\in\mathbb Z^N}c_\alpha z_1^{\alpha_1}\cdots z_N^{\alpha_N},
\qquad c_\alpha\in\NN.
\]
Let $m_1,\ldots,m_N$ be nonempty minors of $X$. A matrix polynomial
$f(X)$ has a positive Laurent expression in those minors if a
positive Laurent polynomial $F$ satisfies
\[
f(X)=F\bigl(m_1(X),\ldots,m_N(X)\bigr)\quad\text{in }\QQ(x_{ij}).
\]
\end{definition}

Equivalently, a positive Laurent polynomial can be written as $P(z)/M(z)$,
where $P$ is a nonzero polynomial with nonnegative integer coefficients
and $M$ is a monomial with nonnegative integer exponents. Positivity
refers to the coefficients in the minor coordinates.

\begin{example}[A Laurent expression for a matrix entry]\label{ex:entry}
For $X=\left(\begin{smallmatrix}a&b\\c&d\end{smallmatrix}\right)$,
the initial minors are $a,b,c,\delta$, where $\delta=ad-bc$.
Solving for $d$ gives
\[
d=\frac{\delta+bc}{a}.
\]
This expression is positive in the initial minors, although $\delta$
itself contains a subtraction when expanded in the matrix entries.
\end{example}

\begin{definition}[Temperley--Lieb algebra]
The algebra $\TL_n(2)$ over $\QQ$ is generated by
$t_1,\ldots,t_{n-1}$, with the rules
\begin{align*}
t_i^2&=2t_i,\\
t_it_jt_i&=t_i &&\text{if }|i-j|=1,\\
t_it_j&=t_jt_i &&\text{if }|i-j|\ge2.
\end{align*}
Its diagram basis $\mathcal B_n$ consists of noncrossing perfect
matchings on boundary vertices in the order
\[
L_1,\ldots,L_n,R_n,\ldots,R_1.
\]
The generator $t_i$ pairs $L_i$ with $L_{i+1}$ and $R_i$ with
$R_{i+1}$. Every other $L_j$ is paired with $R_j$. For the product $\alpha\beta$, we place the diagram of $\beta$
to the left of the diagram of $\alpha$ and identify the intermediate
boundary vertices. Each closed loop contributes a factor of $2$.
Thus the diagram on the left represents the factor applied first.
\end{definition}

There are $\frac1{n+1}\binom{2n}{n}$ basis diagrams. They are also
indexed by $321$-avoiding permutations: a reduced expression
$w=s_{i_1}\cdots s_{i_k}$ corresponds to $t_w=t_{i_1}\cdots t_{i_k}$. This diagram indexing is recalled in
\citet[Section~3]{RhoadesSkandera2005}, where they also define the map $s_i\mapsto t_i-1$ over $\mathbb C$. The following lemma gives a
direct proof over $\QQ$.

\begin{lemma}\label{lem:homomorphism}
There is an algebra homomorphism
\[
\theta:\QQ[S_n]\longrightarrow\TL_n(2),\qquad
\theta(s_i)=t_i-1.
\]
\end{lemma}
\begin{proof}
The images satisfy the Coxeter relations:
$(t_i-1)^2=t_i^2-2t_i+1=1$. If $|i-j|\ge 2$, the TL relations give $t_it_j=t_jt_i$.
Expanding $(t_i-1)(t_j-1)$ and $(t_j-1)(t_i-1)$ therefore gives
the same result. If $|i-j|=1$, expanding gives
\begin{align*}
(t_i-1)(t_j-1)(t_i-1)
&= t_it_jt_i-t_i^2-t_it_j-t_jt_i+2t_i+t_j-1\\
&= t_i+t_j-t_it_j-t_jt_i-1,
\end{align*}
where the second equality uses $t_it_jt_i=t_i$ and $t_i^2=2t_i$.
Interchanging $i$ and $j$ leaves the last expression unchanged, so
$(t_i-1)(t_j-1)(t_i-1)=(t_j-1)(t_i-1)(t_j-1)$.
This proves the braid relation.
\end{proof}

\begin{definition}[TL immanant]
For $\tau\in\mathcal B_n$ and $\sigma\in S_n$, let $f_\tau(\sigma)$
be the coefficient of $\tau$ in the diagram-basis expansion of
$\theta(\sigma)$. Define
\begin{equation}\label{eq:immanant}
\Imm_\tau(X)=\sum_{\sigma\in S_n}f_\tau(\sigma)
\prod_{i=1}^n x_{i,\sigma(i)}.
\end{equation}
\end{definition}

For the diagram $1$, which pairs each $L_i$ with $R_i$, we have
$\Imm_1(X)=\det X$. For each $321$-avoiding permutation $w$, the
monomial $\prod_{i=1}^n x_{i,w(i)}$ occurs in $\Imm_{t_w}(X)$ with
coefficient $1$ \citep[Proposition~3.7]{RhoadesSkandera2005}.
Since these permutations index all basis diagrams, every TL
immanant is nonzero.

\begin{example}\label{ex:three}
For $n=3$, there are six permutations and five diagram basis elements $\mathcal B_3=\{1,t_1,t_2,t_1t_2,t_2t_1\}$.
Expanding $\theta(\sigma)$ for $\sigma\in S_3$ gives,
\[
\Imm_1(X)=\det X,\qquad
\Imm_{t_1t_2}(X)
=x_{12}x_{23}x_{31}-x_{13}x_{22}x_{31}
=x_{31}\Delta_{12,23}(X).
\]
Thus both have positive expressions in minors.
\end{example}

\section{Positive expansions on planar networks}
\label{sec:networks}

We use the standard planar-network and path-matrix conventions of
\citet[Section~2]{RhoadesSkandera2005}. See also the section on planar
networks in \citet{FominZelevinsky2000}.

\begin{definition}[Planar network and path matrix]
A \emph{planar network of order $n$} is a finite acyclic directed
multigraph embedded in a disk, with sources $L_1,\ldots,L_n$ and sinks
$R_1,\ldots,R_n$ in the cyclic boundary order specified above.
Assign each edge $e$ a weight $t_e$. For a directed path $p$, let
$\wt(p)=\prod_{e\in p}t_e$. Its \emph{path matrix} $A$ has entries
\[
A_{ij}=\sum_{p:L_i\to R_j}\wt(p).
\]
\end{definition}

Because the graph is finite and acyclic, every entry is a polynomial
in the edge weights with nonnegative integer coefficients. The weight
of a family of paths is the product of their weights, counting an edge
repeatedly if several paths use it.

We use Lindstr\"om's lemma \citep{Lindstrom1973} in the planar-network
form stated by \citet[Lemma~1]{FominZelevinsky2000}.

\begin{lemma}[Lindstr\"om's lemma]\label{lem:lindstrom}
Let $A$ be the path matrix of a planar network of order $n$.
Let $I=\{i_1,\ldots,i_k\}$ and $J=\{j_1,\ldots,j_k\}$ be subsets
of $[n]$, listed in increasing order. Then $\Delta_{I,J}(A)$ equals
the sum of the weights of all vertex-disjoint path families
$(\pi_1,\ldots,\pi_k)$ in which $\pi_q$ runs from $L_{i_q}$ to
$R_{j_q}$ for each $q=1,\ldots,k$.
\end{lemma}

The corresponding formula for TL immanants allows two paths to meet.
We recall the result needed for the Laurent argument.

\begin{theorem}[{\citet[Theorem~3.4]{RhoadesSkandera2005}}]\label{thm:RS}
For a planar network $G$ with path matrix $A$, and every
$\tau\in\mathcal B_n$, there is a finite set $\mathcal P_\tau(G)$
of path families such that
\begin{equation}\label{eq:RS}
\Imm_\tau(A)=\sum_{\pi\in\mathcal P_\tau(G)}\wt(\pi).
\end{equation}
In each family $\pi=(\pi_1,\ldots,\pi_n)$, the path $\pi_i$ joins
$L_i$ to $R_i$ for every $1\le i\le n$.
The family is \emph{nonintersecting modulo $2$}: the paths $\pi_i$
and $\pi_j$ are vertex-disjoint whenever $i\ne j$ and
$i\equiv j\pmod{2}$.
Consequently, $\Imm_\tau(A)$ is a polynomial in edge weights with
nonnegative integer coefficients, and every edge has exponent at most $2$.
\end{theorem}

The indexing set consists of all such families of \emph{TL type}
$\tau$. To find the type, take the union of the paths and contract
each maximal doubly covered subpath to one vertex. At each vertex
with two incoming and two outgoing branches, pair the incoming
branches with one another and pair the outgoing branches with one
another. Suppress degree-two vertices and discard closed components.
The remaining boundary matching is the TL type
\citep[Section~3]{RhoadesSkandera2005}.

In
our convention a sequence of switches $i_1,\ldots,i_k$ encountered
from left to right produces the permutation $s_{i_k}\cdots s_{i_1}$.
A concatenation of generator diagrams in that same order represents
$t_{i_k}\cdots t_{i_1}$. The change of convention reverses
multiplication in both algebras and fixes each generator, so the rule
$s_i\mapsto t_i-1$ still gives the same coefficient for a given
endpoint permutation and boundary matching. Thus \eqref{eq:RS}
uses the type described with our diagram convention.

For example, the diagram of $t_1t_2$ is drawn with $t_2$ on the left
and $t_1$ on the right. It pairs $L_2$ with $L_3$, $R_1$ with $R_2$,
and $L_1$ with $R_3$. With this convention, the diagram labels in
the path formula agree with those in Example~\ref{ex:three}.

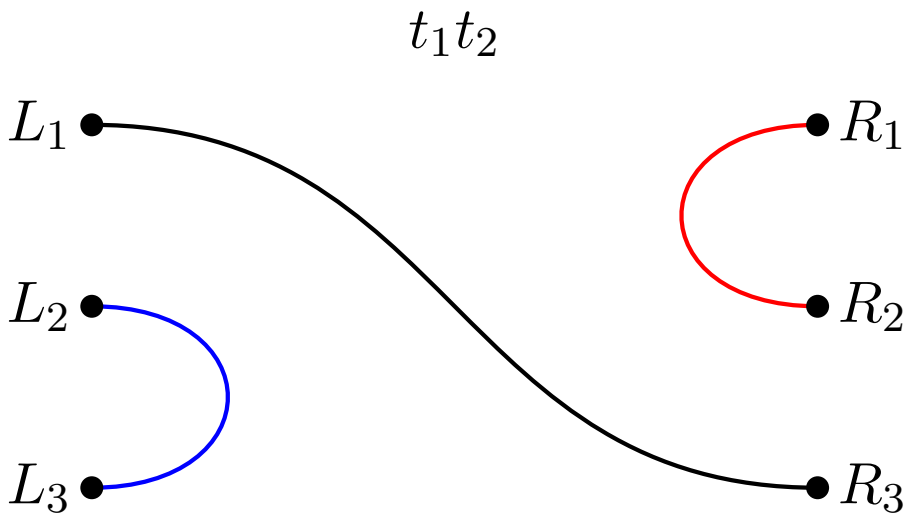
\begin{figure}[H]
\centering
\begin{tikzpicture}[scale=1.2]
  \coordinate (L1) at (0,2);
  \coordinate (L2) at (0,1);
  \coordinate (L3) at (0,0);
  \coordinate (R1) at (4,2);
  \coordinate (R2) at (4,1);
  \coordinate (R3) at (4,0);

  \draw[thick] (L1) .. controls (2,2) and (2,0) .. (R3);
  \draw[thick,blue] (L2) .. controls (1,1) and (1,0) .. (L3);
  \draw[thick,red] (R1) .. controls (3,2) and (3,1) .. (R2);

  \foreach \k in {1,2,3} {
    \fill (L\k) circle (1.8pt);
    \fill (R\k) circle (1.8pt);
    \node[left] at (L\k) {$L_{\k}$};
    \node[right] at (R\k) {$R_{\k}$};
  }

  \node at (2,2.5) {$t_1t_2$};
\end{tikzpicture}
\caption{The diagram of $t_1t_2$, with $t_2$ on the left and
$t_1$ on the right.}
\label{fig:t1t2}
\end{figure}

Removing closed components here determines only the basis diagram
$\tau$. In the subnetwork version of the formula, each such component
contributes a factor of $2$. In \eqref{eq:RS}, the distinct
path families that are nonintersecting modulo $2$ and cover that
subnetwork already account for this multiplicity
\citep[Theorems~3.1 and~3.4]{RhoadesSkandera2005}.

Let $m_e(\pi)$ be the number of paths in the family $\pi$ that use
edge $e$. Then the path formula becomes
\begin{equation}\label{eq:path-monomials}
\Imm_\tau(A)=\sum_{\pi\in\mathcal P_\tau(G)}
\prod_e t_e^{m_e(\pi)}.
\end{equation}
At most one odd-indexed path and one even-indexed path can use the
same edge, so $m_e(\pi)\le 2$.

With the edge weights treated as independent variables, both sides
of \eqref{eq:path-monomials} are polynomials in those variables.
The path formula shows that they agree for every positive
choice of the weights, and the two polynomials are equal. We can therefore substitute Laurent
monomials for the edge weights in this identity.

\begin{example}[Two TL path families]\label{ex:network-two}
Take the network in Figure~\ref{fig:network}, with independent weights
$\lambda,\rho,d_1,d_2$. We have
\[
A=\begin{pmatrix}d_1&d_1\rho\\
\lambda d_1&\lambda d_1\rho+d_2\end{pmatrix}.
\]
\begin{figure}[htbp]
\centering
\begin{tikzpicture}[x=0.9cm,y=1.2cm,>=Stealth]
  \foreach \x in {0,...,5} {
    \draw[->] (\x,1)--(\x+1,1);
    \draw[->] (\x,0)--(\x+1,0);
  }
  \draw[->] (1,0)--node[left]{$\lambda$}(2,1);
  \draw[->] (4,1)--node[right]{$\rho$}(5,0);
  \node[above] at (3.5,1) {$d_1$};
  \node[below] at (3.5,0) {$d_2$};
  \foreach \x in {0,...,6} {
    \fill (\x,1) circle (1.2pt);
    \fill (\x,0) circle (1.2pt);
  }
  \node[left] at (0,1) {$L_1$};
  \node[left] at (0,0) {$L_2$};
  \node[right] at (6,1) {$R_1$};
  \node[right] at (6,0) {$R_2$};
\end{tikzpicture}
\caption{A planar network for $n=2$. The middle horizontal edges
have weights $d_1,d_2$, the slanted edges have weights
$\lambda,\rho$, and every other edge has weight $1$.}
\label{fig:network}
\end{figure}
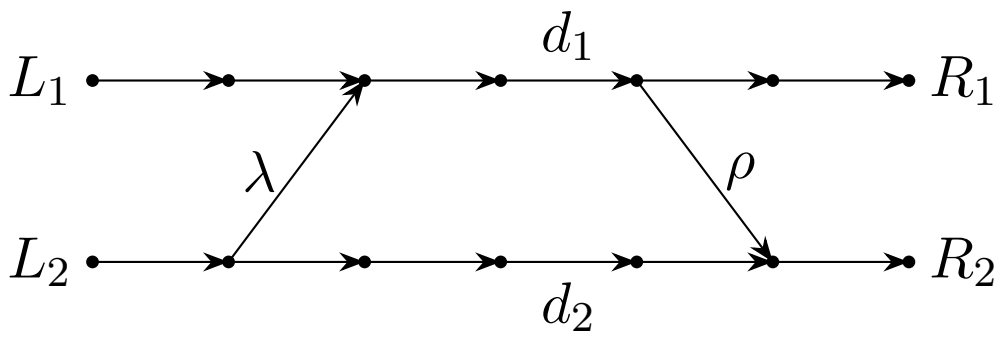
For the identity diagram, the two paths stay at their respective levels,
so $\Imm_1(A)=d_1d_2$. 

For the diagram $t_1$, the path from $L_1$
to $R_1$ stays at level $1$. The path from $L_2$ to $R_2$ uses
the upward slanted edge, the middle edge of weight $d_1$, and the
downward slanted edge. Their weight is $\lambda\rho d_1^2$. Thus
\[
\Imm_1(A)=d_1d_2,\qquad
\Imm_{t_1}(A)=\lambda\rho d_1^2.
\]
\end{example}

\begin{example}[Nonintersecting modulo two]\label{ex:mod-two}
For three paths, Theorem~\ref{thm:RS} requires
$\pi_1$ and $\pi_3$ to be vertex-disjoint. The path $\pi_2$ may
meet either of them. For example, append a third horizontal path of
weight $d_3$ below the network in Example~\ref{ex:network-two},
without adding any edge between levels $2$ and $3$. Its path matrix is
\[
\begin{pmatrix}
d_1&d_1\rho&0\\
\lambda d_1&\lambda d_1\rho+d_2&0\\
0&0&d_3
\end{pmatrix}.
\]
The family in which the first two paths meet has TL type $t_1$ and
weight $\lambda\rho d_1^2d_3$. The third path is disjoint from
both of the first two. This family satisfies the modulo $2$ condition
although it is not a vertex-disjoint family.
\end{example}

\section{Network and its initial-minor coordinates}
\label{sec:coordinates}

To obtain a Laurent expression in
minors, we need to express every essential weight as a Laurent
monomial in those minors. So the choice of the network matters, and there is a canonical network we will use described below.

\begin{theorem}[{\citet[Theorem~5 and Lemma~6]{FominZelevinsky2000}}]\label{thm:FZ}
There is a fixed finite acyclic planar network $G_n$ with $n^2$
essential edges, all other edge weights being $1$, such that every
strictly totally positive $n\times n$ matrix is its path matrix for
a unique positive weighting. Its essential weights and the initial
minors of its path matrix are related by an invertible integer
monomial transformation.
\end{theorem}

Here strictly totally positive means that every minor is positive.
For the factor order below, we compute the initial minors of the path
matrix as products of edge weights. We then solve these equations for
the weights. Substituting the resulting weights gives a path matrix
with the same initial minors as $X$. These minors are nonzero in
$\QQ(x_{ij})$ and determine the matrix uniquely, so the path matrix
equals $X$.

Set, for $1\le j\le i\le n$,
\begin{equation}\label{eq:BC}
B_{i,j}=\Delta_{[i-j+1,i],[1,j]}(X),\qquad
C_{i,j}=\Delta_{[1,j],[i-j+1,i]}(X).
\end{equation}
Thus $B_{i,j}=y_{ij}$, $C_{i,j}=y_{ji}$, and $B_{j,j}=C_{j,j}$.
Use the convention $B_{i,0}=C_{i,0}=1$ for $i\ge0$.
Define the essential weights by
\begin{align}
d_j&=\frac{B_{j,j}}{B_{j-1,j-1}},\qquad 1\le j\le n,\label{eq:diagonal}\\
\lambda_{i,j}
&=\frac{B_{i,j}B_{i-2,j-1}}
{B_{i-1,j}B_{i-1,j-1}},\qquad 1\le j<i\le n,\label{eq:lower}\\
\rho_{i,j}
&=\frac{C_{i,j}C_{i-2,j-1}}
{C_{i-1,j}C_{i-1,j-1}},\qquad 1\le j<i\le n.\label{eq:upper}
\end{align}

Let $E_{ab}$ denote the matrix unit. We use the following ordered
products of elementary Jacobi matrices.
\begin{align}
L&=\prod_{j=1}^{n-1}
\left[\prod_{i=n,n-1,\ldots,j+1}
(\Id+\lambda_{i,j}E_{i,i-1})\right],\label{eq:L}\\
D&=\operatorname{diag}(d_1,\ldots,d_n),\label{eq:D}\\
U&=\prod_{j=n-1,n-2,\ldots,1}
\left[\prod_{i=j+1,j+2,\ldots,n}
(\Id+\rho_{i,j}E_{i-1,i})\right].\label{eq:U}
\end{align}

In each product, the first index listed gives the leftmost factor.
Number the network levels from top to bottom. The factor
$\Id+tE_{i,i-1}$ is the path matrix of a network with $n$ horizontal
edges of weight $1$ and one slanted edge of weight $t$ from level
$i$ to level $i-1$. For $\Id+tE_{i-1,i}$, the slanted edge runs
from level $i-1$ to level $i$. The network for $D$ has one
horizontal edge of weight $d_i$ at each level $i$.

Concatenating these networks in factor order gives $G_n$ with path
matrix $A=LDU$, as in \citet[Figures~4--5]{FominZelevinsky2000}. Proposition~\ref{prop:reconstruction} shows that $A=X$.

\begin{example}[]\label{ex:coordinates-two}
For $X=\left(\begin{smallmatrix}a&b\\c&d\end{smallmatrix}\right)$,
the initial minors are
$a,b,c,\delta$, where $\delta=ad-bc$. The weights are
\[
\lambda=\frac ca,\qquad \rho=\frac ba,\qquad
d_1=a,\qquad d_2=\frac\delta a.
\]
The corresponding factorization is
\[
X=
\begin{pmatrix}1&0\\\lambda&1\end{pmatrix}
\begin{pmatrix}d_1&0\\0&d_2\end{pmatrix}
\begin{pmatrix}1&\rho\\0&1\end{pmatrix}
=\begin{pmatrix}
d_1&d_1\rho\\
\lambda d_1&\lambda d_1\rho+d_2
\end{pmatrix}.
\]
These are the weights of Example~\ref{ex:network-two}. Substitution
into its path matrix gives
\[
\lambda d_1\rho+d_2=\frac{bc+\delta}{a}=d.
\]
The other entries are $a,b,c$. The network therefore reconstructs
$X$, while its immanants become $\delta$ and $bc$.
\end{example}

We now compute the initial minors of this network and recover its
weights from them.

\begin{lemma}[Initial minors of the canonical network]
\label{lem:monomial-minors}
For the path matrix $A=LDU$ in this factor order, with independent
essential weights,
\begin{align}
B_{i,j}(A)&=
\left(\prod_{k=1}^j d_k\right)
\prod_{q=1}^j\prod_{p=q+1}^{i-j+q}\lambda_{p,q},\label{eq:Bproduct}\\
C_{i,j}(A)&=
\left(\prod_{k=1}^j d_k\right)
\prod_{q=1}^j\prod_{p=q+1}^{i-j+q}\rho_{p,q}.\label{eq:Cproduct}
\end{align}
An empty product equals $1$.
\end{lemma}
\begin{proof}
Apply Lindstr\"om's lemma (\ref{lem:lindstrom}) with $r=i-j$. The $q$th path runs
from level $r+q$ to level $q$. Its level at $D$ is at most $q$
because slanted edges in $U$ increase the level number. The levels
at $D$ increase strictly from path $1$ to path $j$ because disjoint
paths preserve their order across the network. Thus the $q$th path
is at level $q$ at $D$ and stays there throughout $U$.

If $i=j$, the $q$th path starts at level $q$ and reaches $D$ at
the same level. Since the slanted edges in $L$ only decrease the
level number, each path stays at its level throughout $L$. The
unique family therefore has weight $d_1\cdots d_j$, which gives
\eqref{eq:Bproduct} when $i=j$.

Now assume $i>j$, so $j\le n-1$. Call the factor block with
second index $q$ in $L$ block $q$.
Inductively, at the start of block $q$, the first $q-1$ paths have
reached levels $1,\ldots,q-1$, and the remaining paths are still
at their source levels. For $k>q$, the first possible upward move
of path $k$ would go from level $r+k$ to level $r+k-1$.
Path $k-1$ still occupies level $r+k-1$ at that step because its
own possible move comes later in the block. Thus every such path
$k$ stays at its source level throughout block $q$.

The $q$th path must reach level $q$ by the end of block $q$
because the later blocks have no edge entering level $q$ from
below. This forces it to use the edges with weights
$\lambda_{r+q,q},\lambda_{r+q-1,q},\ldots,\lambda_{q+1,q}$
in that order. The list is empty when $r=0$. The earlier paths
occupy levels less than $q$, and the later paths remain below
level $r+q$, so the forced moves are disjoint. This completes the
induction and gives a unique disjoint path family. Multiplying
its slanted-edge weights by its middle-edge weights
$d_1,\ldots,d_j$ gives the stated formula for $B_{i,j}(A)$.

Transposing $L$ reverses the factor order and changes $E_{i,i-1}$
to $E_{i-1,i}$. Replacing $\lambda$ by $\rho$ then gives $U$.
Since $C_{i,j}(A)=B_{i,j}(A^T)$, the same argument applied to
$A^T$ gives the formula with $\rho$ in place of $\lambda$.
\end{proof}

\begin{lemma}[]\label{lem:inverse}
The initial minors in Lemma~\ref{lem:monomial-minors} recover the
weights by \eqref{eq:diagonal}--\eqref{eq:upper}.
\end{lemma}
\begin{proof}
Taking $i=j$ in \eqref{eq:Bproduct} gives
$B_{j,j}=\prod_{k=1}^j d_k$, proving \eqref{eq:diagonal}.
For $i>j$, we have
\[
\frac{B_{i,j}}{B_{i-1,j}}
=\prod_{q=1}^j\lambda_{i-j+q,q},\qquad
\frac{B_{i-1,j-1}}{B_{i-2,j-1}}
=\prod_{q=1}^{j-1}\lambda_{i-j+q,q}.
\]
Dividing the first ratio by the second leaves $\lambda_{i,j}$, which is \eqref{eq:lower}. The same calculation for $C$ proves
\eqref{eq:upper}.

To see that the inverse works in the other direction, start with
prescribed nonzero $B_{i,j}$ and $C_{i,j}$ with $B_{j,j}=C_{j,j}$.
The weights obtained from \eqref{eq:diagonal}--\eqref{eq:upper}
are nonzero, and so are the initial minors of their path matrix by
Lemma~\ref{lem:monomial-minors}. Both the prescribed and the computed
minors satisfy the recursion
\[
B_{i,j}=\lambda_{i,j}
\frac{B_{i-1,j}B_{i-1,j-1}}{B_{i-2,j-1}}.
\]
Starting with $B_{i,0}=1$ and
$B_{j,j}=\prod_{k=1}^j d_k$, this determines all $B_{i,j}$,
first by increasing $j$ and then by increasing $i$.
The starting values agree, so the two collections of $B$-minors
agree. The identical argument applies to $C$.
\end{proof}

\begin{lemma}[Uniqueness from initial minors]\label{lem:uniqueness}
Two matrices with the same nonzero initial minors are equal.
\end{lemma}
\begin{proof}
We follow \citet[Lemma~7]{FominZelevinsky2000}. The initial minors
$y_{1j}$ and $y_{i1}$ give the entries of the first row and first
column directly. For $i,j>1$, write
$y_{ij}=y_{i-1,j-1}x_{ij}+R_{ij}$.

The coefficient $y_{i-1,j-1}$ is the determinant left after
deleting the last row and column of the submatrix defining
$y_{ij}$. The remaining term $R_{ij}$ involves only entries
$x_{ab}$ with $a+b<i+j$.

We can therefore recover the remaining entries in order of
increasing $i+j$. At each step, $R_{ij}$ is already known
and $y_{i-1,j-1}$ is nonzero, so
$x_{ij}=(y_{ij}-R_{ij})/y_{i-1,j-1}$ is uniquely determined.
Thus the initial minors determine every entry of the matrix.
\end{proof}

\begin{example}[]\label{ex:recursive-reconstruction}
For $X=\left(\begin{smallmatrix}a&b&c\\d&e&f\\g&h&i\end{smallmatrix}\right)$,
the first row and first column are already known:
\[
a=y_{11},\quad b=y_{12},\quad c=y_{13},\quad
d=y_{21},\quad g=y_{31}.
\]
The recursion in Lemma~\ref{lem:uniqueness} recovers $e$, then $f,h$,
and finally $i$. The identities
\[
y_{22}=ae-bd,\qquad y_{23}=bf-ce,\qquad y_{32}=dh-eg
\]
give
\[
e=\frac{y_{22}+bd}{a},\qquad
f=\frac{y_{23}+ce}{b},\qquad
h=\frac{y_{32}+eg}{d}.
\]
After these entries have been recovered, expand the determinant:
\[
y_{33}=(ae-bd)i-afh+bfg+cdh-ceg.
\]
Since $ae-bd=y_{22}\ne0$, the last entry is
\[
i=\frac{y_{33}+afh-bfg-cdh+ceg}{y_{22}}.
\]
This recovers every entry of $X$ from its initial minors.

\end{example}

The next proposition identifies the initial minors as rational
coordinates and proves the path-matrix identity for a generic matrix.

\begin{proposition}[Rational reconstruction]\label{prop:reconstruction}
The initial minors $y_{ij}(X)$ are algebraically independent and
generate $\QQ(x_{ij})$. If the weights
\eqref{eq:diagonal}--\eqref{eq:upper} are substituted into
\eqref{eq:L}--\eqref{eq:U}, then $LDU=X$ in that field.
\end{proposition}
\begin{proof}

Take independent variables $z_{ij}$. Put $B_{i,j}=z_{ij}$
and $C_{i,j}=z_{ji}$ in the weight formulas
\eqref{eq:diagonal}--\eqref{eq:upper}, keeping the empty-minor
convention, and call the resulting product $LDU$ the matrix $M$.
Its entries are rational functions of the $z_{ij}$.
The two-sided inverse argument in Lemma~\ref{lem:inverse}
shows that its initial minors are
\[
\Delta_{[i-r+1,i],[j-r+1,j]}(M)=z_{ij},
\qquad r=\min(i,j).
\]
Now suppose there were a nonzero polynomial relation among
the initial minors of $X$. Substituting the entries of $M$
for the entries of $X$ would give the same relation among
the independent variables $z_{ij}$ (meaning you can choose one without fixing the others), which is impossible.
Hence the initial minors of $X$ are algebraically independent.

Finally, use the actual initial minors of $X$ in the weight
formulas, and call the resulting product $LDU$ the matrix $N$.
The substitutions are well-defined in $\QQ(x_{ij})$, since
all initial minors of the generic matrix $X$ are nonzero.
The same inverse argument (Lemma \ref{lem:inverse}) shows that $N$ and $X$ have the
same initial minors. Lemma~\ref{lem:uniqueness} gives $N=X$,
proving the reconstruction identity.

Every entry of $N$ is a rational function of the initial
minors of $X$. Since $N=X$, those minors generate
$\QQ(x_{ij})$, as claimed.
\end{proof}

\begin{example}[]\label{ex:coordinates-three}
Write
\[
X=\begin{pmatrix}a&b&c\\d&e&f\\g&h&i\end{pmatrix},\qquad
K=ae-bd,\quad H=bf-ce,\quad V=dh-eg,\quad T=\det X.
\]
Write $y_{ij}=y_{ij}(X)$, the nine initial minors are
\[
\begin{array}{lll}
y_{11}=a,&y_{12}=b,&y_{13}=c,\\
y_{21}=d,&y_{22}=K,&y_{23}=H,\\
y_{31}=g,&y_{32}=V,&y_{33}=T.
\end{array}
\]
The nine essential weights can be written as
\begin{align*}
d_1&=y_{11}=a,&
d_2&=\frac{y_{22}}{y_{11}}=\frac Ka,&
d_3&=\frac{y_{33}}{y_{22}}=\frac TK,\\
\lambda_{2,1}&=\frac{y_{21}}{y_{11}}=\frac da,&
\lambda_{3,1}&=\frac{y_{31}}{y_{21}}=\frac gd,&
\lambda_{3,2}&=\frac{y_{11}y_{32}}{y_{21}y_{22}}=\frac{aV}{dK},\\
\rho_{2,1}&=\frac{y_{12}}{y_{11}}=\frac ba,&
\rho_{3,1}&=\frac{y_{13}}{y_{12}}=\frac cb,&
\rho_{3,2}&=\frac{y_{11}y_{23}}{y_{12}y_{22}}=\frac{aH}{bK}.
\end{align*}
For example, the product in Lemma~\ref{lem:monomial-minors} for
$B_{3,2}$ is
\[
d_1d_2\lambda_{2,1}\lambda_{3,2}
=a\frac Ka\frac da\frac{aV}{dK}=V.
\]
We also have
\[
LDU=\begin{pmatrix}
y_{11}&y_{12}&y_{13}\\[4pt]
y_{21}&\frac{y_{22}+y_{12}y_{21}}{y_{11}}&
\frac{y_{11}y_{23}+y_{13}y_{22}+y_{12}y_{13}y_{21}}{y_{11}y_{12}}\\[8pt]
y_{31}&
\frac{y_{11}y_{32}+y_{31}y_{22}+y_{12}y_{21}y_{31}}{y_{11}y_{21}}&
R(y)
\end{pmatrix}
=\begin{pmatrix}a&b&c\\d&e&f\\g&h&i\end{pmatrix},
\]
where
\begin{align*}
R(y)&=\frac{y_{13}y_{31}}{y_{11}}
+\frac{y_{13}y_{31}y_{22}}{y_{11}y_{12}y_{21}}
+\frac{y_{31}y_{23}}{y_{12}y_{21}}\\
&\quad+\frac{y_{13}y_{32}}{y_{12}y_{21}}
+\frac{y_{11}y_{23}y_{32}}{y_{12}y_{21}y_{22}}
+\frac{y_{33}}{y_{22}}.
\end{align*}
Thus every entry of $LDU$ is explicitly expressed in initial minors.

For an explicit matrix
\[
X_0=\begin{pmatrix}1&1&1\\1&2&3\\1&3&6\end{pmatrix},
\]
all nine initial minors equal $1$, so all nine essential weights equal
$1$. Writing $y_{ij}=y_{ij}(X_0)$, the factors are
\[
\begin{aligned}
L&=\begin{pmatrix}
1&0&0\\
\frac{y_{21}}{y_{11}}&1&0\\
\frac{y_{31}}{y_{11}}&
\frac{y_{31}}{y_{21}}+\frac{y_{11}y_{32}}{y_{21}y_{22}}&1
\end{pmatrix}
=\begin{pmatrix}1&0&0\\1&1&0\\1&2&1\end{pmatrix},\\
D&=\Id,\qquad U=L^T,
\end{aligned}
\]
Thus
\[
LDU=\begin{pmatrix}1&1&1\\1&2&3\\1&3&6\end{pmatrix}=X_0.
\]
\end{example}

\section{The Laurent theorem}
\label{sec:proof}

\begin{lemma}[Positive Laurent substitution]\label{lem:substitution}
Let $F(t_1,\ldots,t_N)\in\NN[t_1,\ldots,t_N]$.
Suppose $t_e=\prod_{r=1}^M z_r^{b_{er}}$ with $b_{er}\in\mathbb Z$.
Then $F(t(z))$ is a Laurent polynomial in $z_1,\ldots,z_M$
with nonnegative integer coefficients.
\end{lemma}
\begin{proof}
Write $F=\sum_\alpha c_\alpha t^\alpha$. Substitution gives
\[
F(t(z))=\sum_\alpha c_\alpha
\prod_{r=1}^M z_r^{\sum_e\alpha_e b_{er}}.
\]
All exponents are integers. If several terms get the same
exponent vector, their nonnegative integer coefficients add together.
\end{proof}

\begin{proof}[Proof of Theorem~\ref{thm:main}]
Give the essential edges of $G_n$ independent weights $t_e$ and set
the other weights to $1$. Let $A(\mathbf t)$ be its path matrix and
let $P_\tau(\mathbf t)$ be the path sum in \eqref{eq:path-monomials}.
By Theorem~\ref{thm:RS}, $\Imm_\tau(A(\mathbf t))=P_\tau(\mathbf t)$
as polynomials in the essential weights.

Let $z=(z_{ij})$ be a list of independent variables, one for each
initial minor. In the weight formulas
\eqref{eq:diagonal}--\eqref{eq:upper}, use $B_{i,j}=z_{ij}$ and
$C_{i,j}=z_{ji}$ for $j\ge 1$, keeping the empty minors equal to $1$.
The resulting weight of essential edge $e$ is a Laurent monomial
$W_e(z)$. We write $W(z)$ for the list of all these weights.
Define
\begin{equation}\label{eq:constructive}
F_\tau(z)
= P_\tau\bigl(W(z)\bigr)
= \sum_{\pi\in\mathcal P_\tau(G_n)}\;
  \prod_{e\ \mathrm{essential}} W_e(z)^{m_e(\pi)}.
\end{equation}
Lemma~\ref{lem:substitution} gives nonnegative integer coefficients
for $F_\tau$. Each coefficient counts families having the same
Laurent monomial.

Now write $z_{ij}=y_{ij}(X)$ in $\QQ(x_{ij})$. The initial
minors are nonzero in this field, and
Proposition~\ref{prop:reconstruction} gives $A(W(y(X)))=X$, where $A(W(y(X)))$ means build the path matrix using those weights.
Substituting the weights $W(y(X))$ into the path formula gives
\begin{equation*}
\Imm_\tau(X)
= P_\tau\bigl(W(y(X))\bigr)
= F_\tau\bigl(y(X)\bigr).
\end{equation*}
This proves \eqref{eq:main}. If $F_\tau$
were zero, then we have the contradiction
$\Imm_\tau(X)\ne 0$.
\end{proof}

\begin{example}[]\label{ex:cubic-laurent}
Let
\[
X=\begin{pmatrix}a&b&c\\d&e&f\\g&h&i\end{pmatrix}.
\]
For the diagram $t_1$, corresponding to $w=213$, we need the
coefficient $f_{t_1}(\sigma)$ of $t_1$ in each $\theta(\sigma)$.
\[
\begin{array}{c|l|r|l}
\sigma&\theta(\sigma)&f_{t_1}(\sigma)&
f_{t_1}(\sigma)\prod_{j=1}^3x_{j,\sigma(j)}\\ \hline
123&1&0&0\\
132&t_2-1&0&0\\
213&t_1-1&1&bdi\\
231&t_1t_2-t_1-t_2+1&-1&-bfg\\
312&t_2t_1-t_2-t_1+1&-1&-cdh\\
321&t_1+t_2-t_1t_2-t_2t_1-1&1&ceg
\end{array}
\]
For example, the coefficient of $t_1$ in
$\theta(321)$ is $1$, so this permutation contributes $+ceg$.
Adding the four nonzero contributions gives
\begin{equation}\label{eq:cubic}
I_{213}(X)=\operatorname{Imm}^{\mathrm{TL}}_{t_1}(X)=bdi-bfg-cdh+ceg.
\end{equation}

The initial minors of $X$ are
\[
\begin{array}{lll}
y_{11}=a,&y_{12}=b,&y_{13}=c,\\
y_{21}=d,&y_{22}=ae-bd=K,&y_{23}=bf-ce=H,\\
y_{31}=g,&y_{32}=dh-eg=V,&y_{33}=\det X.
\end{array}
\]

For $G_3$, the weights from
\eqref{eq:diagonal}--\eqref{eq:upper} are
\begin{align*}
d_1&=a,&d_2&=K/a,&d_3&=\det X/K,\\
\lambda_{2,1}&=d/a,&\lambda_{3,2}&=aV/(dK),\\
\rho_{2,1}&=b/a,&\rho_{3,2}&=aH/(bK).
\end{align*}
The two contributing path families are shown below. Blue solid lines
represent $\pi_1$, red dashed lines represent $\pi_2$, and green
solid lines represent $\pi_3$. Gray edges belong to the network but
are unused by the displayed family. The two paths share the same edges where the red and blue lines
overlap.

\begin{center}
\begin{minipage}[t]{0.49\linewidth}
\centering
\begin{tikzpicture}[x=0.60cm,y=0.9cm,>=Stealth,font=\small]
\foreach \y in {0,1,2} {
  \draw[gray!45,->] (0,\y)--(8,\y);
}
\draw[gray!45,->] (0,0)--(1,1);
\draw[gray!45,->] (1,1)--(2,2);
\draw[gray!45,->] (2,0)--(3,1);
\draw[gray!45,->] (4,1)--(5,0);
\draw[gray!45,->] (5,2)--(6,1);
\draw[gray!45,->] (6,1)--(7,0);
\draw[blue,very thick,->] (0,2)--(8,2);
\draw[red,densely dashed,thick,->] (0,1)--(1,1)--(2,2)--(5,2)--(6,1)--(8,1);
\node[left] at (1.5,1.5) {$\lambda_{2,1}$};
\node[right] at (5.5,1.5) {$\rho_{2,1}$};
\node[above] at (3.5,2) {$d_1$};

\draw[green!50!black,very thick,->] (0,0)--(8,0);
\node[below] at (3.5,0) {$d_3$};

\foreach \j in {1,2,3} {
  \node[left] at (0,3-\j) {$L_{\j}$};
  \node[right] at (8,3-\j) {$R_{\j}$};
}
\end{tikzpicture}

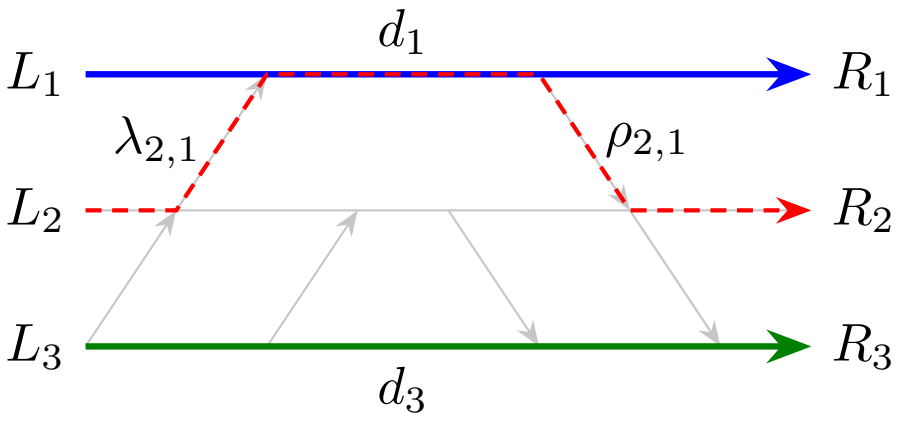
\small (a) The third path stays at level $3$
\end{minipage}
\hfill
\begin{minipage}[t]{0.49\linewidth}
\centering
\begin{tikzpicture}[x=0.60cm,y=0.9cm,>=Stealth,font=\small]
\foreach \y in {0,1,2} {
  \draw[gray!45,->] (0,\y)--(8,\y);
}
\draw[gray!45,->] (0,0)--(1,1);
\draw[gray!45,->] (1,1)--(2,2);
\draw[gray!45,->] (2,0)--(3,1);
\draw[gray!45,->] (4,1)--(5,0);
\draw[gray!45,->] (5,2)--(6,1);
\draw[gray!45,->] (6,1)--(7,0);
\draw[blue,very thick,->] (0,2)--(8,2);
\draw[red,densely dashed,thick,->] (0,1)--(1,1)--(2,2)--(5,2)--(6,1)--(8,1);
\node[left] at (1.5,1.5) {$\lambda_{2,1}$};
\node[right] at (5.5,1.5) {$\rho_{2,1}$};
\node[above] at (3.5,2) {$d_1$};

\draw[green!50!black,very thick,->] (0,0)--(2,0)--(3,1)--(4,1)--(5,0)--(8,0);
\node[left] at (2.5,0.5) {$\lambda_{3,2}$};
\node[right] at (4.5,0.5) {$\rho_{3,2}$};
\node[above] at (3.5,1) {$d_2$};

\foreach \j in {1,2,3} {
  \node[left] at (0,3-\j) {$L_{\j}$};
  \node[right] at (8,3-\j) {$R_{\j}$};
}
\end{tikzpicture}

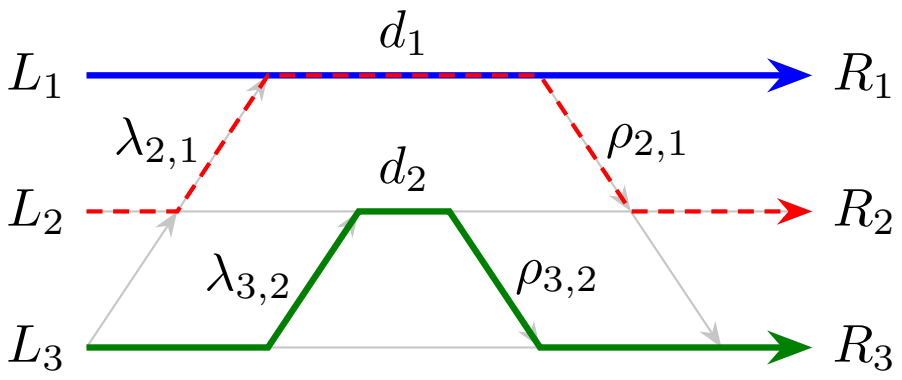
\small (b) The third path visits level $2$
\end{minipage}
\end{center}

In both panels, $\pi_1$ stays at level $1$. The path $\pi_2$
takes $\lambda_{2,1}$ up to level $1$ and $\rho_{2,1}$ back to
level $2$. These two paths share the middle edge of weight $d_1$,
so together they contribute $d_1^2\lambda_{2,1}\rho_{2,1}$.

In panel (a), $\pi_3$ stays at level $3$, contributing $d_3$.
In panel (b), it uses $\lambda_{3,2}$, the middle edge of weight
$d_2$, and $\rho_{3,2}$, contributing
$\lambda_{3,2}d_2\rho_{3,2}$. The paths $\pi_1$ and $\pi_3$
are disjoint in both panels, as required by the modulo $2$ condition.
Contracting the common part of $\pi_1$ and $\pi_2$ and separating
the incoming and outgoing branches gives the $t_1$ diagram.
To see that the two panels show all path families of type $t_1$, $\pi_1$ has only the horizontal
route, and $\pi_2$ must visit level $1$ to create a $t_1$ meeting.
The modulo $2$ condition keeps $\pi_3$ at levels $2$ and $3$.
If $\pi_3$ rises via $\lambda_{3,1}$ or descends via $\rho_{3,1}$,
it meets $\pi_2$ before or after the $t_1$ meeting.
These extra meetings give types $t_1t_2$, $t_2t_1$, or
$t_2t_1t_2=t_2$.
Thus the two family weights give
\begin{align}
I_{213}(X)
&=d_1^2d_3\lambda_{2,1}\rho_{2,1}
+d_1^2d_2\lambda_{2,1}\lambda_{3,2}\rho_{2,1}\rho_{3,2}
\label{eq:cubic-network}\\
&=\frac{bd\det X}{K}+\frac{aHV}{K}.\notag
\end{align}
One can also verify \eqref{eq:cubic-network} by multiplying the
three canonical factors and substituting into \eqref{eq:cubic}.
This gives
\begin{equation}\label{eq:cubic-positive}
I_{213}(X)=
\frac{bd\det X+a\Delta_{12,23}\Delta_{23,12}}
{\Delta_{12,12}}.
\end{equation}
All minors appearing here are initial. As a direct check, expanding
the numerator gives
\begin{align*}
bd\det X+aHV
&=bd(aei-afh-bdi+bfg+cdh-ceg)\\
&\quad+a(bf-ce)(dh-eg)\\
&=(ae-bd)(bdi-bfg-cdh+ceg)\\
&=K I_{213}(X).
\end{align*}
\end{example}

\begin{example}[Changing the minor coordinates]\label{ex:other-coordinates}
For the matrix and immanant of Example~\ref{ex:cubic-laurent},
there is also the positive expression
\begin{equation}\label{eq:cubic-other}
I_{213}(X)=
\frac{\Delta_{12,23}\Delta_{23,12}+bd\Delta_{23,23}}{e},
\end{equation}
because
\[
(bf-ce)(dh-eg)+bd(ei-fh)
=e(bdi-bfg-cdh+ceg).
\]
Formula \eqref{eq:cubic-other} uses a different set of minors.
For each fixed size, Theorem~\ref{thm:main} uses a single set of
initial minors for every diagram.
\end{example}

\begin{corollary}[A common monomial denominator]
\label{cor:denominator}
Write $y_{ij}=y_{ij}(X)$ for the initial minors of $X$.
Define
\[
\mathcal D_n=
\left(\prod_{i=1}^{n-1}y_{ii}^{6}\right)
\left(\prod_{\substack{1\le i,j\le n-1\\i\ne j}}
y_{ij}^{4}\right).
\]
Thus $\mathcal D_n$ contains the sixth power of each
diagonal initial minor and the fourth power of each
off-diagonal initial minor whose indices are both
less than $n$. For $n=1$, set $\mathcal D_1=1$.

For every Temperley--Lieb diagram $\tau$, the product
$\mathcal D_n\Imm_\tau(X)$ is a nonzero polynomial
in the initial minors with nonnegative integer
coefficients. Thus the same monomial $\mathcal D_n$
can serve as a denominator for every TL immanant
of size $n$.
\end{corollary}

\begin{proof}
The proof of Theorem~\ref{thm:main} expresses the immanant
as a sum of contributions from path families. Each
contribution is a product of edge weights, and each
weight is a Laurent monomial in the initial minors.
We bound how large a power of any initial minor can
appear in the denominator of one contribution.

For $i>j$, the minor $y_{ij}=B_{i,j}$ can occur in the denominator
of $\lambda_{i+1,j}$ or $\lambda_{i+1,j+1}$ in \eqref{eq:lower}.
For $i<j$, we have the corresponding possibilities in
\eqref{eq:upper}. A diagonal minor $y_{ii}$ can occur in the
denominator of $d_{i+1}$, $\lambda_{i+1,i}$, or $\rho_{i+1,i}$.
Each occurrence is to the first power. Each weight listed above has first index $\max(i,j)+1$.
Since this index is at most $n$, a minor $y_{ij}$ can appear
in a weight denominator only when $i,j<n$.

By Theorem~\ref{thm:RS}, each edge is used at most twice
in a contributing path family. An off-diagonal minor
can therefore occur in the denominator of a family
contribution to power at most $2\cdot2=4$.
For a diagonal minor, the corresponding bound is
$3\cdot2=6$. Occurrences in numerators can only
reduce these powers.

Multiplying by $\mathcal D_n$ therefore clears every
denominator in every path-family contribution.
All resulting terms have nonnegative integer
coefficients, so their sum does as well.
The product is nonzero because both $\mathcal D_n$
and $\Imm_\tau(X)$ are nonzero.
\end{proof}

\newpage 
\begin{example}[]
\label{ex:denominator}
For $n=3$, Corollary~\ref{cor:denominator} gives the common
denominator
\[
\mathcal D_3=y_{11}^6y_{12}^4y_{21}^4y_{22}^6.
\]
By contrast, Example~\ref{ex:cubic-laurent} gives
\[
I_{213}(X)=
\frac{y_{12}y_{21}y_{33}+y_{11}y_{23}y_{32}}{y_{22}}.
\]
Thus this immanant requires only a small part of the common
denominator. Multiplication by $\mathcal D_3$ gives the positive
polynomial $\mathcal D_3 I_{213}(X)=y_{11}^6y_{12}^5y_{21}^5y_{22}^5y_{33}+y_{11}^7y_{12}^4y_{21}^4y_{22}^5y_{23}y_{32}.$

\end{example}

\paragraph{Acknowledgment.}
I want to thank Pavlo Pylyavskyy for mentioning this problem to me back in 2025 with the idea of using Dodgson Condensation, and for his support when I just started my mathematical career. I also want to thank Joseph McDonough for mentioning Dodgson Condensation at the UMN Combinatorics Seminar where the conversation with him inspired me to approach this problem again. I am grateful for the lectures and talks given out by Anna Weigandt who taught me about Alternating Sign Matrices, which led me to look at Initial Minors later on. Finally, many thanks to Son Nguyen for helpful feedbacks. For AI usage, GPT-6.1 Terra was used to creates examples and diagram in this paper. From these examples generated by GPT-6.1 Terra, the author noticed some patterns and came up with Corollary~\ref{cor:denominator}. GPT-6 Astra is used to check the proofs and citations. All mathematical arguments, computations, and citations have been independently verified by the author.

\bibliographystyle{plainnat}
\bibliography{references}

\end{document}